\pdfoutput=1
\documentclass{article}
\usepackage{chao}
\usepackage{tikz}
\usepackage{booktabs,tabularx}
\usepackage[nameinlink,capitalize,noabbrev]{cleveref}
\hypersetup{pdftitle={Surjective Minimum Violation on Posets},pdfauthor={Yu Cong, Chao Xu, Junran Yu}}

\title{Surjective Minimum Violation on Posets}
\author{Yu Cong\thanks{University of Electronic Science and Technology of China. \texttt{yucong143@gmail.com}.}
  \and
  Chao Xu\thanks{University of Electronic Science and Technology of China. \texttt{thechaoxu@gmail.com}.}
  \and
  Junran Yu\thanks{Nanjing Normal University. \texttt{nnuyu@foxmail.com}.}}
\date{}

\begin{document}
\maketitle
\begin{abstract}
We study the surjective minimum violation problem on finite posets. Given a digraph $D$ with nonnegative arc weights and a fixed finite poset $H$ on $h$ elements, the objective is to find a surjective function $\phi$ from its vertex set to $H$ that minimizes the total weight of arcs $uv$ with $\phi(u)\nleq\phi(v)$. For a poset $H$ with a greatest element $\top$, we establish a complexity dichotomy: if for every $x<\top$ there is exactly one minimal element $a\le x$, we give a deterministic combinatorial algorithm running in $O(m)+n^{O(h^2)}$ time, where $n$ and $m$ are the numbers of vertices and arcs of $D$ respectively; otherwise the problem is NP-hard. A symmetric dichotomy holds for posets with the least element and it can be extended to preorders.
As applications, we obtain polynomial-time algorithms for global linear $k$-cut, global $k$-bicut, and global $k$-reach-cut for fixed $k$, as well as for global directed multicut with any fixed loopless demand digraph.
\end{abstract}

\section{Introduction}\label{sec:intro}
For a fixed pattern digraph $H$, the surjective minimum violation problem $\operatorname{SVIO}(H)$ asks for a surjection $\phi\colon V\to V(H)$ from a weighted digraph $D=(V,A)$ minimizing the total weight of arcs $uv\in A$ with $\phi(u)\phi(v)\notin A(H)$. 
This problem was introduced by Kawarabayashi and Xu~\cite{kx} as a unifying framework for global graph and digraph cut problems.
$\operatorname{SVIO}(H)$ generalizes the minimum $k$-cut and several directed cut problems by choosing the appropriate pattern digraphs $H$.
Kawarabayashi and Xu~\cite{kx} completely characterized the tractable cases of $\operatorname{SVIO}(H)$ when $H$ is a tree.
They also gave polynomial-time algorithms for several other pattern families, including disconnected digraphs, graphs in the variety of paths, and in-stars.
These results yielded algorithms for cut problems such as size-constrained $k$-cut and length-bounded $k$-cut.
However, their methods left open the complexity of $\operatorname{SVIO}(H)$ for most posets.
Even basic poset patterns, such as chains of at least three elements (global linear $3$-cut) and the four-element diamond (global bicut), remained open~\cite{kx,xu-thesis}.
In this paper, we give a complete characterization of the tractable cases when $H$ is a finite poset with a least or a greatest element.

A poset $H$ defines the pattern digraph with an arc $ab$ exactly when $a\le b$, so $\operatorname{SVIO}(H)$ asks for a surjection $\phi\colon V\to H$ minimizing $w(\{uv\in A:\phi(u)\nleq\phi(v)\})$ for an input digraph $D=(V,A)$ with arc weights $w\colon A\to\mathbb R_{\ge0}$.

\begin{theorem}\label{thm:one-extreme}
Let $H$ be a fixed finite poset on $h$ elements with a greatest element $\top$.
If for every $x<\top$ there is exactly one minimal element $a\le x$, then
$\operatorname{SVIO}(H)$ can be solved in $O(m)+n^{O(h^2)}$ time.
Otherwise it is NP-hard.
\end{theorem}

By reversing the order and all input arcs, the symmetric dichotomy holds for a poset with a least element $\bot$, with the condition that every $x>\bot$ lies below a unique maximal element.
A \emph{bounded poset} is a partially ordered set with both a least element $\bot$ and a greatest element $\top$. Every bounded poset satisfies the criterion of \cref{thm:one-extreme}.
To prove \cref{thm:one-extreme}, we first give an $O(m)+n^{O(h^2)}$-time algorithm for finite bounded posets (\cref{thm:svio} in \cref{sec:poset-algorithm,sec:listing,sec:dichotomy}), and then complete the dichotomy in \cref{sec:dichotomy} by reducing the tractable one-extreme cases to bounded posets and proving hardness for the remaining cases. Applications to global directed cut problems and the extension of the dichotomy to finite preorders (\cref{cor:preorders}) are given in \cref{sec:applications}.

The original motivation for this work is to understand how the complexity gap between global and fixed-terminal cut problems generalizes from undirected graphs to digraphs~\cite{global-fixed,berczi,xu-thesis,kx}.
The prototypical example is undirected minimum $k$-cut: given an undirected graph with nonnegative edge weights, find a minimum-weight edge set whose removal leaves at least $k$ connected components, or equivalently, leaves some $k$ vertices pairwise disconnected.
When $k$ is part of the input, minimum $k$-cut is NP-hard~\cite{goldschmidt-hochbaum}, admits a $(2-2/k)$-approximation~\cite{saran-vazirani}, and is W[1]-hard parameterized by $k$~\cite{downey-kcut}.
For any fixed $k$, however, minimum $k$-cut is solvable in polynomial time, whereas its fixed-terminal counterpart (multiterminal cut) is NP-hard even for $k=3$~\cite{dahlhaus}.
Goldschmidt and Hochbaum~\cite{goldschmidt-hochbaum} gave the first polynomial-time algorithm for fixed $k$ in $n^{O(k^2)}$ time, where $n$ is the number of vertices.
Subsequent algorithms improved the running time to $n^{O(k)}$ via randomized contraction~\cite{karger-stein,gupta-opt-kcut}, deterministic greedy tree packing~\cite{thorup-kcut}, and a deterministic LP-relaxation and tree-packing approach~\cite{chekuri-quanrud-xu}.
In digraphs, even two-terminal directed multiway cut is NP-hard~\cite{gvy}, while the complexity of many global directed cut problems for fixed $k$ remained open.

\Cref{thm:one-extreme} yields exact polynomial-time algorithms for several global directed cut problems. \Cref{tab:cut-results} summarizes our bounds and compares them with other global cut problems. Throughout, write $D-F$ for the digraph obtained by deleting the arc set $F$ from $D$. In each problem below, the input is a digraph $D=(V,A)$ with $n$ vertices, $m$ arcs, and nonnegative arc weights $w\colon A\to\mathbb R_{\ge0}$.

\paragraph{Global linear $k$-cut}
Find a minimum-weight arc set $F\subseteq A$ and an ordered tuple of distinct
vertices $t_1,\ldots,t_k\in V$ such that $t_i$ cannot reach $t_j$ in $D-F$
whenever $i<j$.
Global linear $2$-cut is the global minimum directed cut, for which Hao and
Orlin gave a polynomial-time algorithm~\cite{hao-orlin}. For unit arc
weights, the global linear $k$-cut optimum equals the
strong $k$-arc connectivity studied by Day, Oellermann, and Swart~\cite{day-oellermann-swart}:
the minimum number of arcs whose deletion leaves at least $k$
strongly connected components, the maximal sets of mutually reachable vertices.
Undirected minimum $k$-cut is a special case of global linear $k$-cut, obtained by replacing each undirected edge with two opposite arcs of the same weight.
Merging the connected components left by an undirected $k$-cut from the $k$th onward gives a partition $(V_1,\ldots,V_k)$ of $V$ into $k$ nonempty parts whose crossing edges lie in the cut.
Choosing $t_i\in V_{k+1-i}$ and deleting all arcs from $V_b$ to $V_a$ with $b>a$ yields a feasible linear $k$-cut that charges each crossing edge once, so its weight is at most that of the undirected $k$-cut.
Conversely, in any feasible linear $k$-cut $F$, the $k$ terminals lie in distinct strongly connected components of $D-F$, so $D-F$ has at least $k$ strongly connected components.
Ordering all strongly connected components of $D-F$ topologically and merging those from the $k$th onward gives a partition $(V_1,\ldots,V_k)$ of $V$ into $k$ nonempty parts with no arc of $D-F$ from $V_b$ to $V_a$ for $b>a$, so every crossing edge has that orientation in $F$, and the weight of the resulting undirected $k$-cut is at most $w(F)$.
B\'erczi, Chandrasekaran, Kir\'aly, and Madan gave a $\sqrt{2}$-approximation for linear $3$-cut with a
prescribed ordered triple~\cite{linear-tight}, and the same upper bound follows
for global linear $3$-cut. Whether global linear
$k$-cut has an exact polynomial-time algorithm for fixed $k\ge3$ was left
open~\cite{xu-thesis,kx}.

\paragraph{Global $k$-bicut}
Find a minimum-weight arc set $F\subseteq A$ and a $k$-element set $X\subseteq V$
such that for any two distinct vertices of $X$, neither reaches the other
in $D-F$.
Equivalently, $D-F$ must contain $k$ mutually unreachable strongly connected components,
so every feasible global $k$-bicut is also a feasible global linear $k$-cut.
For global $2$-bicut, B\'erczi, Chandrasekaran, Kir\'aly, Lee, and Xu gave a $(2-1/448)$-approximation
and left open whether an optimum could be found in polynomial time~\cite{global-fixed,berczi}.
The improved approximation for linear $3$-cut subsequently lowered the
global $2$-bicut factor to about $1.9973$~\cite{linear-tight}.

\paragraph{Global $k$-reach-cut}
Find a minimum-weight arc set $F\subseteq A$ and a $k$-element set $X\subseteq V$
such that in $D-F$, no vertex can reach two distinct vertices of $X$~\cite{kx}.
Equivalently, $D-F$ must have at least $k$ source strongly connected components
(with no entering arcs). Thus global $k$-reach-cut strengthens
global $k$-bicut.
Previously, the $k$-subpartition algorithm of Bern\'ath and Pap~\cite{bernath-pap-unions}
gave an $O(m)+n^{k+O(1)}$-time algorithm for fixed $k$~\cite{kx}.
While our algorithm does not improve upon the best known running time for $k$-reach cut,
it provides a unified method for studying the problem under $\operatorname{SVIO}$ on posets with a greatest element.

\paragraph{Global directed multicut with demand digraph}
In directed multicut, we are given an arc-weighted digraph $D=(V,A)$ together with a
demand digraph on a prescribed terminal set $V'\subseteq V$ whose arcs specify ordered terminal pairs $st$, and we seek a
minimum-weight arc set $F$ such that $s$ cannot reach $t$ in $D-F$ for every
demand arc $st$. For this fixed-terminal problem, Chekuri and Madan~\cite{chekuri-madan-demand}
showed that, by the Unique Games theorem, for any fixed $k$, directed multicut with $k$
demand pairs is hard to approximate better than a factor of $k$ (matching its flow-cut gap).
In contrast, we study the global version, where the terminals are not prescribed in advance
and may be chosen freely: for a fixed loopless demand digraph $J$ on
$[k]=\{1,\ldots,k\}$, we seek a minimum-weight arc set $F\subseteq A$ and vertices
$x_1,\ldots,x_k\in V$ such that $x_i$ cannot reach $x_j$ in $D-F$ for every
demand arc $ij\in A(J)$.
Indices may share a vertex, and a demand arc $ij$ forces $x_i\ne x_j$ since every vertex reaches itself. Thus global directed multicut specializes to global linear $k$-cut when $A(J)=\{ij:i<j\}$ and to global $k$-bicut (with $X=\{x_1,\ldots,x_k\}$) when $A(J)=\{ij:i\ne j\}$.
By contrast, global $k$-reach-cut is not a special case of global directed multicut, as it constrains reachability from every vertex of $D$ rather than only between the chosen terminals. Correspondingly, linear $k$-cut, $k$-bicut, and global directed multicut all reduce to bounded posets, whereas $k$-reach-cut uses a poset with a greatest element but no least element.
For every fixed $J$, we solve global directed multicut in
$O(m)+n^{O(k^3)}$ time. For acyclic $J$ the bound improves to
$O(m)+n^{O(k^2)}$.

\begin{table}[t]
\centering
\caption{Global cut problems for fixed $k$.}
\label{tab:cut-results}
\small
\setlength{\tabcolsep}{4pt}
\renewcommand{\arraystretch}{1.12}
\begin{tabularx}{\linewidth}{@{}>{\raggedright\arraybackslash}p{.29\linewidth}
  >{\raggedright\arraybackslash}X >{\raggedright\arraybackslash}p{.24\linewidth}@{}}
\toprule
Problem & Previously known & This paper\\
\midrule
Linear $k$-cut & Exact for $k=2$~\cite{hao-orlin}, open for $k\ge3$~\cite{kx,xu-thesis}
  & $O(m)+n^{O(k^2)}$\\
$k$-bicut & About $1.9973$-approximation for $k=2$~\cite{linear-tight}
  & $O(m)+n^{O(k^2)}$\\
Directed multicut & --- & $O(m)+n^{O(k^3)}$\\
$k$-reach-cut & $O(m)+n^{k+O(1)}$~\cite{kx,bernath-pap-unions} & $O(m)+n^{O(k^2)}$\\
\midrule
$k$-cut in graphs & $n^{O(k^2)}$~\cite{goldschmidt-hochbaum}, $n^{O(k)}$~\cite{karger-stein,thorup-kcut,chekuri-quanrud-xu,gupta-opt-kcut}
  & Special case of linear $k$-cut\\
\bottomrule
\end{tabularx}
\end{table}

\section{Preliminaries}\label{sec:preliminaries}

Let $D=(V,A)$ be a digraph with vertex set $V=V(D)$ and arc weights
$w\colon A\to\mathbb R_{\ge0}$. We write $uv$ for an arc from $u$ to $v$.
We allow loops, parallel arcs, and paths of length zero.
For an arc set $F\subseteq A$, write $w(F)=\sum_{e\in F}w(e)$. For $U\subseteq V$, write $D[U]$ for the
induced digraph and $D-U$ for $D[V\setminus U]$. Write $D^{\mathrm{rev}}$
for the digraph obtained by reversing every arc with its weight.

Let $H$ be a finite poset on $h$ elements. A map $\phi\colon V\to H$ \emph{respects} an arc $uv$ if $\phi(u)\le\phi(v)$ and \emph{violates} it otherwise. Write $V_a=\phi^{-1}(a)$ for the vertex class of an element $a\in H$. In a surjection, each element has a representative in its class. When $H$ is bounded, call $\bot$ and $\top$ the \emph{extreme} elements of $H$, and any other element a \emph{middle} element; a vertex mapped to a middle element is a middle vertex. Two elements are \emph{incomparable} if neither is at most the other. A \emph{chain} is a set of pairwise comparable elements.

Before solving an instance, discard loops and
zero-weight arcs and sum parallel weights by ordered pair. This takes
$O(m+n^2)$ time and preserves the cost of every map
$\phi\colon V\to H$, since $\phi(v)\le\phi(v)$ holds on
every loop and zero-weight arcs contribute nothing. We sum parallel weights
again after contractions or arc constructions.

For disjoint $X,Y\subseteq V$, let $w(X,Y)$ be the total weight of arcs from
$X$ to $Y$. Write $\delta^-(X)$ and $\delta^+(X)$ for the sets of arcs
entering and leaving $X$, and $d^-(X)$ and $d^+(X)$ for their weights.
Subscripts restrict these quantities to another digraph or to an induced
subdigraph. For example, $d^-_U(X)=w(U\setminus X,X)$ for $X\subseteq U$.

For disjoint nonempty terminal sets $S,T\subseteq V$, an $S$--$T$ cut is a
partition $(X,Y)$ of $V$ with $S\subseteq X$ and $T\subseteq Y$.
We call $X$ the source shore and $Y$ the sink shore. Its weight is
$w(X,Y)$, and the minimum such weight is $\lambda_D(S,T)$. Contracting each
terminal set reduces the computation of a minimum cut and its shores to an
ordinary source--sink minimum cut, computable by a maximum-flow
algorithm~\cite{edmonds-karp}.

For a digraph $N$ with nonnegative arc weights and a threshold $\tau>0$, a
\emph{root set} at threshold $\tau$ is a set $R\subseteq V(N)$ such that
$d^-_N(Z)\ge\tau$ for every nonempty $Z\subseteq V(N)\setminus R$. We will use
the following special case of the source-location theorem of Ito et
al.~\cite{ito-source} (see also~\cite[Theorem~1.1]{barasz-source}).

\begin{theorem}[Source-location theorem~\cite{ito-source,barasz-source}]\label{thm:source-location}
For every digraph $N$ with nonnegative real arc weights and every threshold
$\tau>0$, the minimum size of a root set for $N$ at threshold $\tau$ equals the
maximum number of pairwise disjoint nonempty sets $Z\subseteq V(N)$ with
$d^-_N(Z)<\tau$.
\end{theorem}

\section{Algorithm for bounded posets}\label{sec:poset-algorithm}

We first prove the polynomial-time algorithm for finite bounded posets.

\begin{theorem}\label{thm:svio}
For every finite bounded poset $H$ on $h$ elements, $\operatorname{SVIO}(H)$ can be solved in $O(m)+n^{O(h^2)}$ time.
\end{theorem}

For a finite bounded poset $H$ on $h$ elements, a surjection $\phi\colon V\to H$ exists if and only if $n\ge h$. For $h=1$, the constant
map has cost zero. For $h\ge2$, we try every ordered pair of distinct
vertices $s,t\in V$ and prescribe them to $\top,\bot$, respectively, solving
each rooted subproblem in the same way that global minimum cut reduces to
$s$--$t$ cuts. For $h=2$, the violated arcs go from the $\top$ class
to the $\bot$ class, hence one minimum $s$--$t$ cut suffices per pair.

For $h\ge3$, list the $r=h-2$ middle elements of $H$ in any order. With $s,t$
fixed as above, a map is \emph{feasible} if it is surjective and maps $s$
to $\top$ and $t$ to $\bot$.

\begin{lemma}\label{lem:poset-family}
Let $H$ be a bounded poset with $r\ge1$ middle elements, and let $D$ admit
a feasible map with $s,t$ prescribed to $\top,\bot$, respectively.
Given only $(D,s,t,r)$, one can construct a family $\mathcal F$ of
$n^{O(r)}$ subsets of $V$ in $n^{O(r)}$ time, such that every optimal map $\phi$ that uses the fewest middle vertices among optima satisfies both properties below.
\begin{enumerate}
\item For every incomparable pair $x,y\in H$, at least one of $V_x$ or $V_y$
belongs to $\mathcal F$.
\item For middle elements $a\le b$, some $Z\in\mathcal F$ contains every $V_x$
with $a\le x\le b$ and is disjoint either from all $V_y$ with $y<a$
or from all $V_y$ with $y>b$.
\end{enumerate}
\end{lemma}

Using \cref{lem:poset-family}, the algorithm in \cref{fig:svio-algorithm}
assigns each vertex $v\in V$ a list $L(v)\subseteq H$ of at most two candidate
images, keeping in $U$ the vertices not yet given a list. Once every element of
$H$ is the unique candidate for some vertex, any choice of $\phi(v)\in L(v)$ for
each $v\in V$ yields a feasible map.

\begin{figure}[!htbp]
\begin{algo}
\textul{\textsc{Bounded-poset-SVIO}$(D,w,H)$}:\\
Handle $n<h$ and $h\le 2$ as above.\\
For each ordered pair of distinct $s,t\in V$:\\
\>$\mathcal F\gets\textsc{CandidateFamily}(D,s,t,r)$\\
\>$L(s)\gets\{\top\}$;\enspace $L(t)\gets\{\bot\}$;\enspace $U\gets V\setminus\{s,t\}$\\
\>\Comment{Eliminate incomparable pairs until the remaining $H$ is a chain using \cref{lem:poset-family}~(1)}\\
\>While $H$ has an incomparable pair $\{x,y\}$, branch over all $a\in\{x,y\}$ and $W\in\mathcal F$ with $W\subseteq U$:\\
\>\>$L(v)\gets\{a\}$ for $v\in W$;\enspace $U\gets U\setminus W$;\enspace $H\gets H\setminus\{a\}$\\
\>\Comment{Shrink the chain $H$ from its endpoints until $|H|=2$ using \cref{lem:poset-family}~(2)}\\
\>While $|H|>2$ (a chain $c_1<\cdots<c_\ell$), branch over all $Z\in\mathcal F$ and $b\in\{c_1,c_\ell\}$:\\
\>\>$L(v)\gets\{c_1,c_\ell\}$ for $v\in U\setminus Z$;\enspace $U\gets U\cap Z$;\enspace $H\gets H\setminus\{b\}$\\
\>$L(v)\gets H$ for $v\in U$\\
\>\Comment{Fix a representative for each middle element to ensure surjectivity}\\
\>For each injection $\rho$ from the middle elements to $V$ with $a\in L(\rho(a))$ for all $a$:\\
\>\>$L(\rho(a))\gets\{a\}$ for every middle element $a$.\\
\>\>Compute a feasible map $\phi$ from $L$ by one minimum $s$--$t$ cut.\\
Return a cheapest map found.
\end{algo}
\caption{Finding a minimum-cost surjection onto a bounded poset $H$.}
\label{fig:svio-algorithm}
\end{figure}

\begin{proof}[\cref{thm:svio}, given \cref{lem:poset-family}]
Fix an optimal choice of extreme representatives $s,t$ and an optimal map $\phi$ with as few middle vertices as possible.
In \cref{fig:svio-algorithm}, for each incomparable pair $\{x,y\}$ in $H$, property~1 of \cref{lem:poset-family} gives some $a\in\{x,y\}$ with $V_a\in\mathcal F$. Since $V_a$ is disjoint from the classes already removed, $V_a\subseteq U$, so some branch sets $L(v)=\{a\}$ on $V_a$ and removes $a$ from $H$. When no incomparable pair remains, $H$ is a chain containing $\bot,\top$, and every $v\in U$ has $\phi(v)\in H$.

Write the current chain $H$ as $c_1<\cdots<c_\ell$. For $\ell\ge3$, apply \cref{lem:poset-family}
property~2 to $c_2\le c_{\ell-1}$. The resulting set $Z\in\mathcal F$ contains all
strict interior classes and avoids one endpoint class $V_b$ with $b\in\{c_1,c_\ell\}$. Among vertices
in $U$, those outside $Z$ have $\phi(v)\in\{c_1,c_\ell\}$ and those
in $U\cap Z$ have $\phi(v)\in H\setminus\{b\}$.
By induction, some branch reaches $|H|=2$ with $\phi(v)\in L(v)$ for every $v\in V$.

Surjectivity of $\phi$ supplies an injection $\rho$ from the middle elements to $V$
with $\phi(\rho(a))=a\in L(\rho(a))$ for every middle element $a$.
Conversely, fixing $\rho$ and the two extremes $s,t$ makes every map computed
from $L$ surjective.

Fix every vertex with a singleton list in $L$. Every remaining vertex $v$ has a
two-element list $\{a_v,b_v\}$ with $a_v<b_v$, obtained as the endpoints of the
chain at some step. Hence the intervals $[a_v,b_v]$ are pairwise nested.
Because the algorithm enumerates all branches, some branch produces $L$ with
$\phi(v)\in L(v)$ for every $v\in V$, so it remains to find a minimum-cost map
choosing one element from each $L(v)$. This is an instance of binary submodular
energy minimization~\cite{kz} and reduces to one minimum $s$--$t$ cut as
follows. Form an auxiliary digraph on $\{s,t\}$ and the unfixed vertices, where
an $s$--$t$ cut $(X,Y)$ maps each unfixed vertex $v$ to $b_v$ if $v\in X$ and to
$a_v$ if $v\in Y$. For each arc $uv\in A$ between two unfixed vertices, nesting
ensures $a_u<b_v$ and $b_u>a_v$ and rules out having both $a_u>a_v$ and
$b_u>b_v$. If $a_u>a_v$, then $uv$ is violated precisely when $v\in Y$, so we add the arc
$sv$. If $b_u>b_v$, then $uv$ is violated precisely when
$u\in X$, so we add $ut$. Otherwise $uv$ is violated
when $u\in X$ and $v\in Y$, so we add $uv$.
In all cases the edge weight is $w(uv)$.
Every arc between two fixed vertices is ignored since they contribute a fixed cost to the objective. For a fixed vertex $u$ with
$L(u)=\{c\}$ and an unfixed vertex $z$, transitivity with $a_z<b_z$ leaves
three cases for an arc $uz\in A$: always respected ($c\le a_z$, cost $0$),
always violated ($c\nleq b_z$, cost $w(uz)$), or violated precisely when
$z\in Y$ ($c\le b_z$ and $c\nleq a_z$), in which case we add $sz$ of weight
$w(uz)$. Symmetrically, for $zu\in A$, we add $zt$ of weight $w(zu)$ if $a_z\le c$ and $b_z\nleq c$ (violated precisely when $z\in X$), and ignore it otherwise.
Every $s$--$t$ cut then has weight equal, up to an additive
constant, to the cost of the corresponding map, so one minimum $s$--$t$ cut
finds an optimal map for $L$. Taking a cheapest branch therefore yields an
optimal map.

The initial preprocessing takes $O(m+n^2)$ time. For each of at most $n^2$
choices of $s,t$, there are $h-2$ element removals, each with at most
$2|\mathcal F|$ choices. There are at most $n^r$ choices of representatives
per branch, and a minimum cut takes $n^{O(1)}$ time. Since
$r=h-2$ and $|\mathcal F|\le n^{O(r)}$, the total time is
$O(m)+n^{O(h^2)}$.
\end{proof}

\section{Separating vertex sets via directed \texorpdfstring{$S$--$T$}{S-T} cuts}\label{sec:listing}

It remains to prove \cref{lem:poset-family}.
In an optimal surjection $\phi\colon V\to H$, consider a target middle region $K$, which is either a single class $V_x$ (property~1) or an interval of middle classes (property~2).
The partial order naturally places the remaining vertices into a lower region $P$ containing $t$ and an upper region $Q$ containing $s$ so that every respected arc outside the target starts in $P$ or ends in $Q$.
Both properties of \cref{lem:poset-family} then reduce to the following listing problem: for unknown pairwise disjoint sets $P,K,Q$, produce a polynomial-size list containing a set that includes $K$ and avoids $P$.
Symmetrically, solving the same problem in $D^{\mathrm{rev}}$ yields a set containing $K$ and avoiding $Q$. When $P,K,Q$ partition $V$, taking the intersection of two sets recovers $K$.

Our approach is inspired by the containment property in hypergraph $k$-cut~\cite[Lemma~4]{chandrasekaran-chekuri}, where shores of minimum $S$--$T$ cuts provide information about parts of an optimal partition.
In a digraph $D=(V,A)$ with nonnegative real arc weights, given disjoint sets $P,Q\subseteq V$ and nonempty terminal sets $S\subseteq Q$ and $T\subseteq P$, let $F=\delta^-(P)\cup\delta^+(Q)$ and call $\Delta=w(F)-\lambda_D(S,T)$ the \emph{excess}.
Since $Q$ is a feasible source shore and $P$ is a feasible sink shore for $S$--$T$ cuts, $\lambda_D(S,T)\le\min\{d^+(Q),d^-(P)\}\le w(F)$, hence $\Delta\ge0$.
Intuitively, two conditions allow directed cuts to separate $K$ from $P$ using only a bounded number of extra terminals: small excess $\Delta$ ensures that separating $S\cup K$ from $P$ costs at most $\Delta$ more than a minimum $S$--$T$ cut, while a small root set $R_0$ for $D[K]$ ensures that once a few vertices of $K$ are added as source terminals, moving any remaining part of $K$ to the sink shore incurs a large cut weight.

In this section we first show how to construct such a polynomial-size list when both the excess $\Delta$ and the root set size $|R_0|$ are constant.
For disjoint nonempty terminal sets $S',T'$ and $z>\lambda_D(S',T')$, consider the intersection of the source shores of all $S'$--$T'$ cuts of weight strictly below $z$.
For $z$ sufficiently close to $\lambda_D(S',T')$, this intersection is the smallest minimum source shore by submodularity.
For each vertex $v\notin S'\cup T'$, let $f_v=\lambda_D(S',T'\cup\{v\})$.
A cut cheaper than $z$ can put $v$ on the sink shore exactly when $f_v<z$, so this intersection equals $S'\cup\{v\notin S'\cup T': f_v\ge z\}$.
As $z>\lambda_D(S',T')$ varies, this set changes only at the values $f_u>\lambda_D(S',T')$ (and equals $S'$ when $z>\max_v f_v$).
The algorithm \textsc{ListRooted} in \cref{fig:rooted-algorithm} lists these intersections over all extensions adding at most $\beta$ terminals.
\begin{figure}[!htbp]
\begin{algo}
\textul{\textsc{ListRooted}$(D,S,T,\beta)$}:\\
$L\gets\varnothing$\\
For each disjoint extension $S'\supseteq S$, $T'\supseteq T$ with $|S'\setminus S|+|T'\setminus T|\le\beta$:\\
\>$L\gets L\cup \{S'\}$\\
\>For each $v\notin S'\cup T'$:\\
\>\>$f_v\gets\lambda_D(S',T'\cup\{v\})$\\
\>For each $u\notin S'\cup T'$ with $f_u>\lambda_D(S',T')$:\\
\>\>$L\gets L\cup \bigl\{S'\cup\{v\notin S'\cup T':f_v\ge f_u\}\bigr\}$\\
Return $L$.
\end{algo}
\caption{Listing intersections of source shores by forcing one additional vertex at a time onto the sink shore.}
\label{fig:rooted-algorithm}
\end{figure}

\begin{lemma}\label{lem:bicut-rooted}
Let $P,K,Q$ be pairwise disjoint vertex sets in a digraph $D$ with nonnegative
real arc weights, and let $S\subseteq Q$ and $T\subseteq P$ be nonempty
terminal sets with excess $\Delta$. If $R_0$ is a root set for $D[K]$ at threshold $\tau>0$, then for every integer
$\beta\ge |R_0|+10\Delta/\tau$,
$\textsc{ListRooted}(D,S,T,\beta)$ returns a list that contains a set including $K$ and disjoint from
$P$.
\end{lemma}

We prove \cref{lem:bicut-rooted} using two auxiliary lemmas.
Recall that a root set $R_0\subseteq V(N)$ for a digraph $N$ at threshold $\tau>0$ satisfies $d^-_N(Z)\ge\tau$ for every nonempty $Z\subseteq V(N)\setminus R_0$.
For a vector $a\in \R^V$ and $Z\subseteq V$, write $a(Z)=\sum_{v\in Z}a_v$.

\begin{lemma}\label{lem:supply}
Let $N$ be a digraph with nonnegative real arc weights, let
$R_0$ be a root set for $N$ at threshold $\tau>0$, and let $\mu\in\R_{\ge0}^{V(N)}$ be a vector with $L=\mu(V(N))$. There exists a set
$R\supseteq R_0$ with $|R\setminus R_0|\le 4L/\tau$
such that $d^-_N(Z)\ge\mu(Z)$ for every $Z\subseteq V(N)\setminus R$.
\end{lemma}
\begin{proof}
If $L=0$, take $R=R_0$. Otherwise $R_0$ is nonempty since $d^-_N(V(N))=0<\tau$.
Write $U=V(N)$ and form $G$ by adding a sink $t^*$ and arcs $vt^*$ of capacity $\mu_v$ for $v\in U$.
For $X\subseteq U$, we have $d_G^+(X)=\mu(X)+d_N^+(X)=
L-\mu(U\setminus X)+d_N^-(U\setminus X)$.
Thus it suffices to find $R\supseteq R_0$ with $|R\setminus R_0|\le 4L/\tau$
such that every source shore containing $R$ has capacity at least $L$.

Starting with $R_1=R_0$, repeatedly add a vertex of $U\setminus R_1$ to $R_1$ if this increases $\lambda_G(R_1,\{t^*\})$ by at least $\tau/2$.
Let $c\le L$ be the final cut value, so $|R_1\setminus R_0|\le 2c/\tau$.
Take a maximum flow $f$ from $R_1$ to $t^*$ and let $M$ be its residual digraph.
For every subset $X\supseteq R_1$, flow conservation gives $d_M^+(X)=d_G^+(X)-c$.
For every nonempty $Z\subseteq U\setminus R_1$, conservation inside $Z$ gives
\[
   d^-_{M[U]}(Z)=d^-_N(Z)-\sum_{v\in Z}f(vt^*)
   \ge \tau-\sum_{v\in Z}f(vt^*),
\]
where the inequality holds since $R_0$ is a root set for $N$ at threshold $\tau$.
Hence every nonempty $Z\subseteq U\setminus R_1$ with $d^-_{M[U]}(Z)<\tau/2$ satisfies $\sum_{v\in Z}f(vt^*)>\tau/2$.
Since $\sum_{v\in U}f(vt^*)=c$, at most $2c/\tau$ pairwise disjoint nonempty subsets of $U\setminus R_1$ satisfy $d^-_{M[U]}(Z)<\tau/2$.
Let $M'$ be obtained from $M[U]$ by deleting all arcs entering vertices of $R_1$.
This preserves the entering weights on subsets of $U\setminus R_1$, so at most $|R_1|+2c/\tau$ pairwise disjoint nonempty sets in $M'$ have entering weight below $\tau/2$.
By \cref{thm:source-location}, $M'$ has a root set $R$ at threshold $\tau/2$ of size at most $|R_1|+2c/\tau$.
Since no arc of $M'$ enters $R_1$, we have $R_1\subseteq R$. Hence $R$ is also a root set for $M[U]$ at threshold $\tau/2$, with $|R\setminus R_1|\le 2c/\tau$ and $|R\setminus R_0|=|R_1\setminus R_0|+|R\setminus R_1|\le 4c/\tau\le 4L/\tau$.

It remains to show that $d_G^+(X)\ge L$ for every $R\subseteq X\subseteq U$.
This holds with equality for $X=U$, so assume $X\subsetneq U$.
By the stopping rule, every $v\in U\setminus X$ lies in a source shore $Y\supseteq R_1$ with $d_G^+(Y)<c+\tau/2$, hence $d_M^+(Y)<\tau/2$.
Choose an inclusion-minimal collection $X_1,\ldots,X_j$ ($j\ge1$) of these shores covering $U\setminus X$, and let $X_0=X$, so $X_0,\ldots,X_j$ cover $U$.
For each $k\in[j]$, let $Z_k$ be the set of vertices of $U$ covered only by $X_k$ among $X_0,\ldots,X_j$.
By minimality each $Z_k$ is nonempty.
Since each $Z_k$ avoids $R\subseteq X_0$, we have $d^-_{M[U]}(Z_k)\ge\tau/2$.
Every arc in $\delta_M^+(U)$ goes from $\bigcup_{i=0}^j X_i$ to $t^*$, so it leaves some $X_i$.
Every arc in $\delta^-_{M[U]}(Z_k)$ goes from $U\setminus Z_k=\bigcup_{i\ne k}X_i$ to $Z_k$, so it leaves some $X_i$ with $i\ne k$.
Since $\{t^*\},Z_1,\ldots,Z_j$ are pairwise disjoint, the arc sets $\delta_M^+(U)$ and $\delta^-_{M[U]}(Z_1),\ldots,\delta^-_{M[U]}(Z_j)$ are pairwise disjoint.
Using $d_M^+(X_i)<\tau/2$ for $i\in[j]$, $d_M^+(U)=L-c$, and $d^-_{M[U]}(Z_k)\ge\tau/2$ for $k\in[j]$, we obtain
\[
   d_M^+(X)+j\tau/2
   > \sum_{i=0}^j d_M^+(X_i)
   \ge d_M^+(U)+\sum_{k=1}^j d^-_{M[U]}(Z_k)
   \ge L-c+j\tau/2.
\]
Hence $d_M^+(X)>L-c$, so $d_G^+(X)>L$.
\end{proof}

\begin{lemma}\label{lem:bicut-two-shores}
Let $P',Q'$ be disjoint vertex sets in a digraph with nonnegative arc
weights, and let $F=\delta^-(P')\cup\delta^+(Q')$. If $X$ and $Y$ are
disjoint vertex sets with $P'\cup Q'\subseteq X\cup Y$, then
$d^+(Q'\cap X)+d^-(P'\cap Y)\le w(F)+w(X,Y)$.
\end{lemma}
\begin{proof}
An arc leaving $Q'\cap X$ either leaves $Q'$ or enters $Q'\cap Y$.
An arc entering $P'\cap Y$ either enters $P'$ from outside or comes from
$P'\cap X$. Thus each arc counted on the left belongs to $F$ or goes from
$X$ to $Y$. An arc counted twice goes from $Q'\cap X$ to $P'\cap Y$ and
contributes to both terms on the right.
\end{proof}

\begin{proof}[\cref{lem:bicut-rooted}]
Since \textsc{ListRooted}$(D,S,T,\beta)$ tries every disjoint extension $(S',T')$ of $(S,T)$ adding at most $\beta$ terminals, it suffices to prove the existence of one such extension whose output includes $K$ and avoids $P$.
First, starting with $T'=T$, repeatedly add a vertex $p\in P\setminus T'$ to $T'$ while doing so increases $\lambda_D(S\cup K,T')$ by at least $\tau/2$.
This value starts at least $\lambda_D(S,T)$ and never exceeds $d^-(P)\le w(F)$, since $P$ is a feasible sink shore throughout. Thus at most $2\Delta/\tau$ vertices are added.
Let $f_K=\lambda_D(S\cup K,T')$ be its final value.

To separate arcs internal to $K$ from the rest of the digraph, delete the arcs internal to $K$ to obtain $D'$, and let $c(U)=\lambda_{D'}(S\cup U,T')$ for $U\subseteq K$.
Then $c(K)=f_K$.
Take a cut $(X,Y)$ attaining $c(\varnothing)=w_{D'}(X,Y)$.
Because $Q\cap X$ is a feasible $S$--$T$ source shore, $P\cap Y$ is a feasible $(S\cup K)$--$T'$ sink shore, and neither boundary contains an arc internal to $K$, we have
\[
  \lambda_D(S,T)+c(K)
  \le d^+_{D'}(Q\cap X)+d^-_{D'}(P\cap Y)
  \le w(F)+c(\varnothing),
\]
where the second inequality applies \cref{lem:bicut-two-shores} in $D'$.
Hence $c(K)-c(\varnothing)\le\Delta$.
Moreover, $c$ is nondecreasing and submodular (the intersection and union of minimum source shores for $U_1,U_2$ are feasible for $U_1\cap U_2$ and $U_1\cup U_2$, and $d^+_{D'}$ is submodular).

Order $K$ as $v_1,\ldots,v_{|K|}$, let $U_i=\{v_1,\ldots,v_i\}$ (with $U_0=\varnothing$), and take the greedy increments $\mu_{v_i}=c(U_i)-c(U_{i-1})\ge0$~\cite{edmonds-submodular}, which sum to $L=c(K)-c(\varnothing)\le\Delta$.
For any $Z\subseteq K$, adding its vertices to $K\setminus Z$ in this order bounds each step's increment by $\mu_{v_i}$ via submodularity, giving $c(K\setminus Z)\ge f_K-\mu(Z)$.

Apply \cref{lem:supply} to $D[K]$ with its weights halved (for which $R_0$ is a root set at threshold $\tau/2$) to obtain $R_0\subseteq R\subseteq K$ with $|R\setminus R_0|\le 8\Delta/\tau$ and $d^-_{D[K]}(Z)/2\ge\mu(Z)$ for every $Z\subseteq K\setminus R$.
Since the other half of $d^-_{D[K]}(Z)$ is at least $\tau/2$ for nonempty $Z$, we have $d^-_{D[K]}(Z)\ge\mu(Z)+\tau/2$ for every nonempty $Z\subseteq K\setminus R$.

Let $S'=S\cup R$.
For any $S'$--$T'$ cut $(X,Y)$ with $Z=K\cap Y$, its weight in $D'$ is at least $c(K\setminus Z)$ and its internal weight in $D[K]$ is $d^-_{D[K]}(Z)$, so its total weight is at least $f_K$ if $Z=\varnothing$ and at least $f_K+\tau/2$ otherwise.
Since any minimum $(S\cup K)$--$T'$ cut is feasible for $S',T'$, we also have $\lambda_D(S',T')\le f_K$, and hence $\lambda_D(S',T')=f_K$.
For each $v\in K\setminus R$, forcing $v$ onto the sink shore gives $f_v\ge f_K+\tau/2$; for each $p\in P\setminus T'$, the stopping rule gives $f_p\le\lambda_D(S\cup K,T'\cup\{p\})<f_K+\tau/2$.
Since $|R|+|T'\setminus T|\le |R_0|+10\Delta/\tau\le\beta$, the extension $(S',T')$ fits the budget, and the listed set $S'\cup\{v\notin S'\cup T':f_v\ge f_K+\tau/2\}$ (for threshold $z=f_K+\tau/2>\lambda_D(S',T')$) contains $K$ and avoids $P$.
\end{proof}

\section{Candidate family and the dichotomy}\label{sec:dichotomy}

We first prove \cref{lem:poset-family}. Recall that $r=h-2$ is the number of middle elements in a bounded poset. The algorithm \textsc{CandidateFamily} in \cref{fig:family-algorithm} constructs the candidate family $\mathcal F$.

\begin{figure}
\begin{algo}
\textul{\textsc{CandidateFamily}$(D,s,t,r)$}:\\
$b\gets 586r$\\
$\mathcal X^+\gets\textsc{ListRooted}(D,\{s\},\{t\},b)$;\enspace $\mathcal X^-\gets\textsc{ListRooted}(D^{\mathrm{rev}},\{t\},\{s\},b)$\\
$\mathcal F\gets\{W\subseteq V\setminus\{s,t\}:1\le |W|<6r\}$\\
For each $X\in\mathcal X^+$ and $Y\in\mathcal X^-$:\enspace $\mathcal F\gets\mathcal F\cup\{X\cap Y\}$\\
For each $X_1,X_2,X_3\in\mathcal X^+$:\enspace $\mathcal F\gets\mathcal F\cup\{X_1\cup X_2\cup X_3\}$\\
For each $Y_1,Y_2,Y_3\in\mathcal X^-$:\enspace $\mathcal F\gets\mathcal F\cup\{Y_1\cup Y_2\cup Y_3\}$\\
Return $\mathcal F$.
\end{algo}
\caption{Constructing the candidate family from small vertex sets and the lists for $D$ and $D^{\mathrm{rev}}$.}
\label{fig:family-algorithm}
\end{figure}

Since \textsc{ListRooted} returns $n^{b+O(1)}$ sets in $n^{b+O(1)}$ time and $b=O(r)$, \textsc{CandidateFamily} produces $n^{O(r)}$ sets in $n^{O(r)}$ time.
Moreover, for any disjoint sets $S\ni s$ and $T\ni t$ of size $r+1$, every extension of $(S,T)$ by at most $584r$ terminals appears in $\mathcal X^+$ (and symmetrically in $\mathcal X^-$).

Fix an optimal map $\phi$ of cost $\nu$ with the fewest middle vertices.
For disjoint sets $P,Q\subseteq V$ with $t\in T\subseteq P$ and $s\in S\subseteq Q$, we call the vertices of $S$ and $T$ \emph{marks}.
A \emph{marked assignment} maps $P\cup Q$ to $H$ so that $s\mapsto\top$, $t\mapsto\bot$, and for every middle element $a\in H\setminus\{\bot,\top\}$, both $S$ and $T$ contain a vertex mapped to $a$.
Recall that $F=\delta^-(P)\cup\delta^+(Q)$ and $\Delta=w(F)-\lambda_D(S,T)$, and let $I$ be the violated arcs internal to $P$ or to $Q$.

\begin{lemma}\label{lem:marked-shores}
For every marked assignment on $(P,Q,S,T)$, $\Delta\le 2\bigl(w(F\cup I)-\nu\bigr)$.
\end{lemma}
\begin{proof}
Take a minimum $S$--$T$ cut $(X,Y)$. Keep the assignment on $Q\cap X$
and map all other vertices to $\bot$. The result is feasible because $Q\cap X$
contains $S$ and $t$ lies outside it. Likewise, keeping the assignment on
$P\cap Y$ and mapping all other vertices to $\top$ gives a feasible map.
Their violations either lie inside the two retained sets, contributing
disjoint subsets of $I$, or leave $Q\cap X$ or enter $P\cap Y$. By
\cref{lem:bicut-two-shores}, the latter contributions sum to at most
$w(F)+\lambda_D(S,T)$. Each map costs at least $\nu$, so
$2\nu\le w(F)+w(I)+\lambda_D(S,T)$.
Since $F$ and $I$ are disjoint and weights are nonnegative,
$\Delta = w(F)-\lambda_D(S,T) \le 2w(F)+w(I)-2\nu \le 2\bigl(w(F\cup I)-\nu\bigr)$.
\end{proof}

Call a set $B$ of middle elements \emph{order-convex} if $x,z\in B$ and $x\le y\le z$ imply $y\in B$.
For nonempty $B$ of this kind, let ${\downarrow}B=\{x\in H:x\le y\text{ for some }y\in B\}$, and write $P,W,Q$ for the preimages under $\phi$ of $({\downarrow}B)\setminus B$, $B$, and $H\setminus{\downarrow}B$, respectively, so that $t\in P$ and $s\in Q$.
Because both ${\downarrow}B$ and $({\downarrow}B)\setminus B$ are downward closed, every arc outside $D[W]$ respected by $\phi$ starts in $P$ or ends in $Q$.

For a digraph $N$ with $|V(N)|\ge q\ge1$, let $\tau^-(N,q)$ be the smallest $\gamma$ for which $N$ contains $q$ disjoint nonempty vertex sets $U_1,\ldots,U_q$ with $d^-_N(U_i)\le\gamma$ for each $i$.
Define $\tau^+(N,q)$ analogously with $d^+_N(U_i)\le\gamma$.
By \cref{thm:source-location}, $\tau^-(N,q)$ is the largest threshold at which $N$ has a root set of size less than $q$.
Recall that $V_x=\phi^{-1}(x)$ for each $x\in H$.

\begin{lemma}\label{lem:poset-positivity}
In the setting of \cref{lem:poset-family}, let
$B\subseteq H\setminus\{\bot,\top\}$ be nonempty and order-convex, let
$W=\bigcup_{x\in B}V_x$ for an optimal map $\phi$ using the fewest middle vertices, and let $q>r$ satisfy
$|W|\ge q$. Then $\tau^-(D[W],q)>0$ and $\tau^+(D[W],q)>0$.
\end{lemma}
\begin{proof}
Let $P,W,Q$ be the partition of $V$ defined for $B$ above (the preimages under $\phi$ of $({\downarrow}B)\setminus B$, $B$, and $H\setminus{\downarrow}B$).
Suppose for contradiction that $\tau^-(D[W],q)=0$, so $D[W]$ contains $q$ disjoint nonempty sets $U_1,\ldots,U_q$ with $d^-_{D[W]}(U_i)=0$.
Define a new map $\phi'$ by pairing $U_1,\ldots,U_r$ bijectively with the $r$ middle elements of $H$, mapping $P$ to $\bot$, and mapping all remaining vertices to $\top$.
Since $t\in P$, $s\in Q$, and each $U_i$ is nonempty, $\phi'$ is feasible.
Every arc outside $D[W]$ respected by $\phi$ starts in $P$ or ends in $Q$, so $\phi'$ still respects it.
Inside $D[W]$, any arc violated by $\phi'$ must enter some $U_i$ for $1\le i\le r$. Because $d^-_{D[W]}(U_i)=0$, these arcs contribute zero weight.
Hence $\phi'$ has cost at most $\nu$, yet its middle vertices $\bigcup_{i=1}^r U_i$ form a proper subset of $W$, contradicting the choice of $\phi$.
Reversing $D$ and the order on $H$ while swapping $s$ and $t$ gives $\tau^+(D[W],q)>0$.
\end{proof}

\begin{proof}[\cref{lem:poset-family}]
In both cases of \cref{lem:poset-family} we use \cref{lem:bicut-rooted} with at most $24r$ roots and
$\Delta/\tau\le56r$. These bounds keep the number of guessed terminals in $O(r)$, since
$\beta=24r+10(56r)=584r$.

\emph{Incomparable elements.}
Let $x,y$ be two incomparable middle elements in $H$. If either class has fewer than $6r$ vertices,
it is already in $\mathcal F$. Otherwise let $\alpha$ be
$\max_{z\in \set{x,y}}\min\{\tau^-(D[V_z],2r),\tau^+(D[V_z],2r)\}$.
Both values are positive by \cref{lem:poset-positivity}. Exchange $x,y$ if
necessary so that the maximum is attained at $x$. Then
$\tau^-(D[V_x],2r)\ge\alpha$ and $\tau^-(D^{\mathrm{rev}}[V_x],2r)=\tau^+(D[V_x],2r)\ge\alpha$,
so by \cref{thm:source-location} both $D[V_x]$ and $D^{\mathrm{rev}}[V_x]$ have a root set of size less than $2r$ at threshold $\alpha$.
Meanwhile, since $\min\{\tau^-(D[V_y],2r),\tau^+(D[V_y],2r)\}\le\alpha$, $D[V_y]$ contains $2r$ disjoint nonempty sets $Z_1,\ldots,Z_{2r}$ whose leaving weights are all at most $\alpha$, or whose entering weights are all at most $\alpha$.
In the latter case, reverse the digraph and the order and interchange $s,t$.

Take $P,W,Q$ for the order-convex pair $B=\{x,y\}$, hence $W=V_x\cup V_y$.
Form the two shores $Q\cup\bigcup_{j=1}^r Z_j$ and $P\cup\bigl(V_y\setminus\bigcup_{j=1}^r Z_j\bigr)$. Assign middle elements and marks to the
first $r$ sets and to the last $r$ sets separately. Map $Q$ to $\top$,
and map $P$ and the vertices of $V_y$ outside all $Z_j$ to $\bot$.
Together with $s$ and $t$, these are the required marks on the two sets.
Every arc between $V_x$ and $V_y$ was already violated. No arc internal
to $V_x$ is charged, and a charged arc internal to $V_y$ must leave some
$Z_j$, since the remaining vertices map to $\bot$ on the side containing $P$.
Thus $w(F\cup I)\le\nu+2r\alpha$ and \cref{lem:marked-shores} gives
$\Delta\le4r\alpha$. With $\tau=\alpha$, apply \cref{lem:bicut-rooted}
in both $D$ and $D^{\mathrm{rev}}$. Reversal exchanges the marked shores and preserves
the excess. The two outputs contain $V_x$ and avoid opposite shores whose
union is $V\setminus V_x$. Their intersection is therefore $V_x\in\mathcal F$.

\emph{Intervals.}
For middle elements $a\le b$, take the order-convex set $B=[a,b]$. Then
$W=\bigcup_{a\le x\le b}V_x$, $P$ contains every class strictly below
$a$, and $Q$ contains every class strictly above $b$.
If $|W|<6r$, use $W\in\mathcal F$. Otherwise both $\tau^-(D[W],6r)$ and
$\tau^+(D[W],6r)$ are positive by \cref{lem:poset-positivity}. Reverse the
digraph and order, interchanging $P,Q$, if needed so that
$\alpha=\tau^-(D[W],6r)\ge\tau^+(D[W],6r)$. It suffices to cover $W$ while
avoiding $P$ in this orientation.

In $D[W]$, take $6r$ disjoint nonempty sets $U_1,\ldots,U_{6r}$ with $d^-_W(U_j)\le\alpha$ for each $j$, and choose one vertex $v_j\in U_j$ from each.
Independently take $6r$ disjoint nonempty sets $L_1,\ldots,L_{6r}$ in $D[W]$ with $d^+_W(L_j)\le\alpha$ for each $j$, and divide them into two groups of $3r$.
Then at least one group contains at most $3r$ of $v_j$. 
Assume this group is $L_1,\ldots,L_{3r}$ and let $E^*$ be the union.
Select $3r$ sets $U_j$ with $v_j\notin E^*$.
Replacing each selected $U_j$ by $U_j\setminus E^*$ gives $3r$ nonempty sets that are disjoint from one another and from $L_1,\ldots,L_{3r}$.
Their entering weights in $D[W]$ sum to at most $3r\alpha+d^+_W(E^*)\le6r\alpha$, since every newly entering arc leaves $E^*$ and has its head in at most one set $U_j\setminus E^*$.

Divide the $3r$ sets $U_j\setminus E^*$ and the $3r$ sets $L_1,\ldots,L_{3r}$ each into three groups of $r$ sets.
Write $C_i$ and $E_i$ for the unions of the $i$th groups, respectively for $i\in\{1,2,3\}$, so that $\sum_{i=1}^3(d^-_W(C_i)+d^+_W(E_i))\le 6r\alpha+3r\alpha=9r\alpha$.

We claim that there are sets $K_1,K_2,K_3$ covering $W$, with $K_i\subseteq W\setminus(C_i\cup E_i)$, such that each $D[K_i]$ has a root set of size less than $24r$ at threshold $\alpha/4$.
To see this, delete from $D[W]$ all arcs entering any $C_i$ or leaving any $E_i$ to form $N_0$; the deleted arcs have total weight at most $9r\alpha$.
In any disjoint family of nonempty sets $Z\subseteq W$ with $d^-_{N_0}(Z)<\alpha/2$, at most $6r-1$ satisfy $d^-_W(Z)<\alpha$ by the choice of $\alpha$.
Each remaining set loses more than $\alpha/2$ in entering weight from deleted arcs, so there are fewer than $18r$ remaining sets.
By \cref{thm:source-location}, $N_0$ has a root set $R$ of size less than $24r$ at threshold $\alpha/2$.
For each $i\in\{1,2,3\}$, start by removing $C_i$, which has no entering arc in $N_0$. Then repeatedly remove a nonempty set avoiding $R$ whose entering weight in the remaining digraph is below $\alpha/4$. Let $O_i$ be the union of all removed sets and let $K_i=W\setminus(O_i\cup E_i)$.
On $W\setminus O_i$, the set $R\setminus O_i$ is a root set at threshold $\alpha/4$, and removing $E_i$ changes no entering weight on subsets of $K_i$ because no arc leaves $E_i$ in $N_0$; hence $R\cap K_i$ is a root set of size less than $24r$ at threshold $\alpha/4$ for $N_0[K_i]$, and therefore also for $D[K_i]$.
Moreover, $O_i$ and $O_j$ are disjoint for $i\ne j$: otherwise choose intersecting removed sets $B_p$ and $B'_q$ in the two removal orders with $p+q$ minimum.
Their intersection $Z=B_p\cap B'_q$ avoids $R$ because $C_i,C_j$ are disjoint and all later removed sets avoid $R$.
Every arc entering $Z$ in $N_0$ entered $B_p$ or $B'_q$ at its removal (otherwise its tail lay outside $Z$ and had already been removed by step $p$ in $O_i$ and by step $q$ in $O_j$, contradicting the minimality of $p+q$), so $d^-_{N_0}(Z)<\alpha/4+\alpha/4=\alpha/2$, contradicting the choice of $R$.
Since each vertex of $W$ belongs to at most one $O_i$ and at most one $E_i$, it belongs to at least one $K_i$, proving the claim.

For each $i$, use shores $P\cup C_i$ and $Q\cup E_i$. Map $P$ to $\bot$ and $Q$ to $\top$, pair the $r$ sets $U_j\setminus E^*$ in $C_i$ bijectively with the $r$ middle elements of $H$, do the same for the $r$ sets $L_j$ in $E_i$, and mark one vertex in each set together with $t\in P$ and $s\in Q$.
Every arc of $F\cup I$ within $D[W]$ enters one of the $r$ sets $U_j\setminus E^*$ in $C_i$ or leaves one of the $r$ sets $L_j$ in $E_i$.
These entering weights sum to at most
$6r\alpha$, and each of the $r$ leaving weights is at most $\alpha$. Thus
$w(F\cup I)\le\nu+7r\alpha$ and $\Delta\le14r\alpha$ by 
\cref{lem:marked-shores}. With $\tau=\alpha/4$, \cref{lem:bicut-rooted} gives a
listed set $X_i$ containing $K_i$ and avoiding $P\cup C_i$. Then $X_1\cup X_2\cup X_3\in\mathcal F$ contains $W$ and avoids $P$. In the
reversed orientation this excludes the original $Q$, as required.
\end{proof}

\begin{lemma}\label{lem:poset-hardness}
Let $H$ be a fixed finite poset. If some nonmaximal element lies above two distinct minimal elements
or some nonminimal element lies below two distinct maximal elements, then $\operatorname{SVIO}(H)$ is NP-hard.
\end{lemma}

\begin{proof}[\cref{thm:one-extreme}]
\Cref{lem:poset-hardness} gives the hardness direction.
Assume $n\ge h\ge2$, since $n<h$ is infeasible and a singleton target has
cost zero. The sets $B_i=\{x:a_i\le x<\top\}$ for the minimal elements
$a_1,\ldots,a_q$ partition $H\setminus\{\top\}$. Elements in different
branches $B_i$ are incomparable, and each $B_i\cup\{\top\}$ is bounded.
Choose an optimal map $\phi$ with the fewest vertices below $\top$ and let
$X_i=\phi^{-1}(B_i)$, $p_i=|B_i|$. The cost is $\sum_i c_i$, where $c_i$
is $d^-(X_i)$ plus the weight of violations inside $X_i$, since every arc
entering $X_i$ is violated and every arc to $\top$ is respected.

In $D[X_i]$ there cannot be $2p_i$ disjoint nonempty sets each of entering
weight at most $c_i/(2p_i)$. Keep the $p_i$ receiving the least weight from
$V\setminus X_i$, map them to distinct elements of $B_i$, and map the rest
of $X_i$ to $\top$. The new contribution is at most the total weight
entering the kept sets, at most $c_i/2+d^-(X_i)/2\le c_i$. This shrinks
$X_i$ without increasing the cost. Since there are finitely many cut weights,
\cref{thm:source-location} gives a root set of size at most $2p_i-1$ at
some threshold $\tau_i>c_i/(2p_i)$, including when $c_i=0$.

Order the branches by nonincreasing $c_i/p_i$. Add two isolated vertices
$s,t$ to obtain $D'$. Apply \cref{lem:bicut-rooted} with $K=X_i$,
$Q=S=\{s\}$, $T=\{t\}$ and $P=\{t\}\cup\bigcup_{j>i}X_j$. The minimum
cut has weight zero and the excess satisfies
\[
  \Delta=d^-(P)\le\sum_{j>i}c_j
  \le \frac{c_i}{p_i}\sum_{j>i}p_j \le 2h\tau_i .
\]
Since the root set has size at most $2p_i-1<2h$ and $\Delta/\tau_i\le 2h$, the budget in \cref{lem:bicut-rooted} is at most $2h+10(2h)=22h$.
Thus one call to $\textsc{ListRooted}(D',\{s\},\{t\},22h)$ lists, for
each $i$, a set $Y_i$ containing $X_i$ and avoiding all later $X_j$.

Guess the branch order, one listed set per branch, and a vertex $z$ for $\top$.
Assign each covered vertex of $V\setminus\{z\}$ to its first set, giving disjoint
$U_i$. Discard the trial if some $|U_i|<p_i$. For each $i$, contract $V\setminus U_i$
to $s_i$, add $vs_i$ of sufficiently large weight for every $v\in U_i$, and apply
\cref{thm:svio} with target $B_i\cup\{\top\}$. Mapping $U_i$ onto $B_i$ and
$s_i$ to $\top$ costs at most $w(A)$. Every optimum therefore respects the added
arcs, placing $s_i$ above all images and hence at $\top$.

Combine the maps on the $U_i$ and use $\top$ elsewhere. Each violation is
charged once, by the branch of its head. With $\phi(z)=\top$ and the order
and sets above, earlier sets avoid $X_i$, so $X_i\subseteq U_i$ for all $i$.
This trial admits $\phi$. After summing parallel weights, the list takes
$n^{O(h)}$ time to construct. Since $q\le h\le n$, taking the cheapest
of the $n^{O(h^2)}$ trials costs $n^{O(h^2)}$ time.
\end{proof}

\begin{proof}[\cref{lem:poset-hardness}]
By duality, take $a,b\le c<d$ with $a,b$ distinct and minimal. Reduce from unweighted
three-terminal cut~\cite{dahlhaus} on an undirected graph $G$ with terminals
$x,y,z$ and $N$ nonterminals. Let $M=|E(G)|+1$. Replace each edge by two
opposite unit arcs. Make a vertex $u_\ell$ for each $\ell\in H$, identifying
$u_a=x$, $u_c=y$ and $u_d=z$. Protect $u_\ell u_{\ell'}$ for every
$\ell<\ell'$ and $xv,vz$ for every nonterminal $v$ with weight $(N+1)M$.
For each nonterminal $v$ add $yv,vx$ of weight $M$, counting parallel copies separately.

A terminal partition maps its parts to $a,c,d$, respectively, and each
$u_\ell$ to $\ell$. Each nonterminal violates one weight-$M$ arc and each
crossing edge costs one. Thus the cost is $NM$ plus the cut size, less than
$(N+1)M$. An optimum $f$ therefore respects the protected arcs.
Every vertex is reachable by protected arcs from some $u_m$ with $m$ minimal.
Surjectivity therefore forces the images of these $u_m$ to be
the distinct minimal elements of $H$. In particular $f(y)>f(x)$ because
$f(y)$ lies above the distinct minimal elements $f(x)$ and $f(u_b)$.

Each pair $yv,vx$ therefore costs at least $M$. The upper bound permits
exactly one violation per pair. If $f(y)=f(z)$, the respected arc and $f(x)\le f(v)\le f(z)$ force $f(v)\in\{f(x),f(z)\}$,
leaving only $h-3$ new vertices for the other
$h-2$ elements. Thus $f(x)<f(y)<f(z)$. Partition $V(G)$ into the classes
of $f(x)$ and $f(z)$ and their complement. This separates the terminals,
and every crossing edge has a violated orientation by antisymmetry.
The optimum is $NM$ plus the minimum cut size, with polynomially bounded weights.
\end{proof}

\section{Applications}\label{sec:applications}

\subsection{Global linear \texorpdfstring{$k$}{k}-cut, global \texorpdfstring{$k$}{k}-bicut, and global \texorpdfstring{$k$}{k}-reach-cut}\label{sec:global bicut}

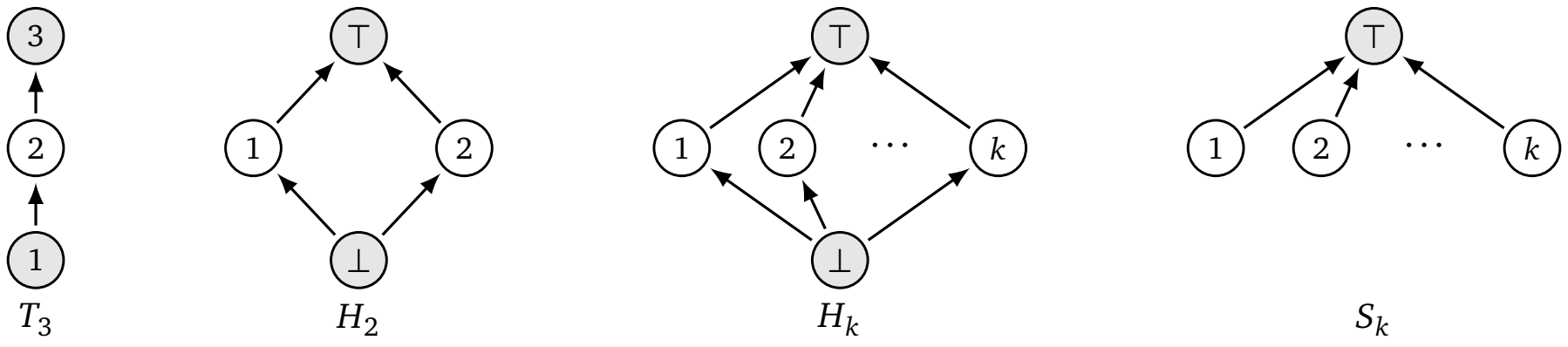
\begin{figure}[!htb]
\centering
\begin{tikzpicture}[
  x=1cm, y=1cm, >=latex,
  vtx/.style={circle, draw=black, fill=white, line width=0.55pt,
              minimum size=12pt, inner sep=0pt, font=\scriptsize},
  ext/.style={circle, draw=black, fill=black!10, line width=0.55pt,
              minimum size=12pt, inner sep=0pt, font=\scriptsize},
  arc/.style={->, draw=black, line width=0.6pt, shorten <=1.2pt, shorten >=1.2pt},
  lbl/.style={font=\footnotesize, inner sep=1pt}
]
  \begin{scope}[shift={(0,0)}]
    \node[ext] (p1) at (0.00, 0.00) {$1$};
    \node[vtx] (m1) at (0.00, 0.85) {$2$};
    \node[ext] (q1) at (0.00, 1.70) {$3$};
    \draw[arc] (p1) -- (m1);
    \draw[arc] (m1) -- (q1);
    \node[lbl] at (0.00, -0.45) {$T_3$};
  \end{scope}

  \begin{scope}[shift={(2.45,0)}]
    \node[ext] (p2) at (0.00, 0.00) {$\bot$};
    \node[vtx] (a2) at (-0.80, 0.85) {$1$};
    \node[vtx] (b2) at (0.80, 0.85) {$2$};
    \node[ext] (q2) at (0.00, 1.70) {$\top$};
    \draw[arc] (p2) -- (a2);
    \draw[arc] (p2) -- (b2);
    \draw[arc] (a2) -- (q2);
    \draw[arc] (b2) -- (q2);
    \node[lbl] at (0.00, -0.45) {$H_2$};
  \end{scope}

  \begin{scope}[shift={(6.10,0)}]
    \node[ext] (pk) at (0.00, 0.00) {$\bot$};
    \node[vtx] (c1) at (-1.20, 0.85) {$1$};
    \node[vtx] (c2) at (-0.40, 0.85) {$2$};
    \node[lbl] at (0.40, 0.85) {$\cdots$};
    \node[vtx] (ck) at (1.20, 0.85) {$k$};
    \node[ext] (qk) at (0.00, 1.70) {$\top$};
    \draw[arc] (pk) -- (c1);
    \draw[arc] (pk) -- (c2);
    \draw[arc] (pk) -- (ck);
    \draw[arc] (c1) -- (qk);
    \draw[arc] (c2) -- (qk);
    \draw[arc] (ck) -- (qk);
    \node[lbl] at (0.00, -0.45) {$H_k$};
  \end{scope}

  \begin{scope}[shift={(10.15,0)}]
    \node[vtx] (s1) at (-1.20, 0.85) {$1$};
    \node[vtx] (s2) at (-0.40, 0.85) {$2$};
    \node[lbl] at (0.40, 0.85) {$\cdots$};
    \node[vtx] (sk) at (1.20, 0.85) {$k$};
    \node[ext] (qs) at (0.00, 1.70) {$\top$};
    \draw[arc] (s1) -- (qs);
    \draw[arc] (s2) -- (qs);
    \draw[arc] (sk) -- (qs);
    \node[lbl] at (0.00, -0.45) {$S_k$};
  \end{scope}
\end{tikzpicture}
\caption{Pattern posets for global linear $3$-cut ($T_3$), global $k$-bicut ($H_k$), and global $k$-reach-cut ($S_k$).}
\label{fig:svio-patterns}
\end{figure}

Global linear $k$-cut is $\operatorname{SVIO}(T_k)$ for the chain $T_k$ with $1<\cdots<k$~\cite{kx}. Terminal $t_i$ is mapped to $k+1-i$. For global $k$-bicut the target is the bounded poset $H_k$ with $k$ incomparable elements $1,\ldots,k$ between $\bot$ and $\top$ (\cref{fig:svio-patterns}). For $k=2$ this is the four-element reduction for bicut~\cite{berczi,kx}.

\paragraph{Global $k$-bicut}
For $H_k$ with $n\ge k$, form $D^+$ by adding two new vertices $t,s$ to $D$
together with arcs $tv$ and $vs$ of sufficiently large weight for every $v\in V$.
Any surjection $\phi\colon V(D^+)\to H_k$ with minimum cost satisfies $\phi(t)=\bot$ and $\phi(s)=\top$ and respects all added arcs.
Given a feasible $k$-bicut $(F,\{x_1,\ldots,x_k\})$, set $\phi(t)=\bot$,
$\phi(s)=\top$, and map each $v\in V$ to $\bot$ if no $x_i$ reaches $v$ in
$D-F$, to $i$ if only $x_i$ does, and to $\top$ if at least two terminals do.
Then $\phi$ is
surjective and it respects every added arc and only violates arcs in $F$.
Conversely, in any optimal surjection on $D^+$, representatives of the middle
elements are original vertices and are mutually unreachable after deleting the
violated original arcs.

The two targets have $k$ and $k+2$ elements, respectively, and $D^+$ has $n+2$
vertices and $m+2n$ arcs. Thus \cref{thm:svio} solves
global linear $k$-cut and global $k$-bicut in $O(m)+n^{O(k^2)}$ time. For linear $k$-cut
with distinct given vertices $s,t$ as first and last terminals (and $n\ge k$),
add arcs $tv$ for $v\in V\setminus\{t\}$ and $vs$ for $v\in V\setminus\{s\}$ of
sufficiently large weight and solve $\operatorname{SVIO}(T_k)$. As above, every optimal
surjection maps $t$ to $1$ and $s$ to $k$, and representatives
of the intermediate elements in decreasing order give the other $k-2$ terminals.
The running time is again $O(m)+n^{O(k^2)}$.

\paragraph{Global linear $k$-cut}
If $F$ is a feasible linear $k$-cut, its terminals lie in distinct strongly
connected components of $D-F$. Ordering the components of $D-F$ topologically
as $C_1,\ldots,C_s$ ($s\ge k$) and mapping $C_j$ to $\min\{j,k\}$ gives a
surjection onto $T_k$ violating only arcs in $F$. Conversely, for any
surjection $\phi\colon V\to T_k$, picking $t_i\in\phi^{-1}(k+1-i)$ and deleting
the violated arcs gives a feasible linear $k$-cut. Hence global linear $k$-cut
is equivalent to $\operatorname{SVIO}(T_k)$, solvable in $O(m)+n^{O(k^2)}$ time
by \cref{thm:svio}, and for unit arc weights ($n\ge k$) its optimum equals the
strong $k$-arc connectivity~\cite{day-oellermann-swart}.

\paragraph{Global $k$-reach-cut}
For global $k$-reach-cut, the pattern is the $(k+1)$-element poset $S_k$ with $k$ incomparable minimal elements $1,\ldots,k$ below a greatest element $\top$ and no least element~\cite{kx}, which satisfies the criterion of \cref{thm:one-extreme}.
For $n\ge k$, form $D^*$ by adding a new vertex $s$ to $D$ together with arcs $vs$ of sufficiently large weight for every $v\in V$. Any surjection $\phi\colon V(D^*)\to S_k$ with $\phi(s)=\top$ respects all added arcs and costs at most $w(A)$.
Surjectivity maps some vertex $w$ to $\top$, and if $w\in V$ then respecting $ws$ gives $\top=\phi(w)\le\phi(s)$, so $\phi(s)=\top$ in every optimum. Given a feasible $k$-reach-cut $(F,\{x_1,\ldots,x_k\})$, the sets $C_i=\{v\in V:v\text{ reaches }x_i\text{ in }D-F\}$ are pairwise disjoint and nonempty with all entering arcs in $F$.
Mapping each $C_i$ to $i$ and all remaining vertices of $D^*$ (including $s$) to $\top$ gives a surjection onto $S_k$ violating only arcs in $F$.
Conversely, in any optimal surjection on $D^*$, choosing one representative $x_i\in\phi^{-1}(i)\subseteq V$ for each $i=1,\ldots,k$ gives $k$ distinct terminals such that, after deleting the violated original arcs, no arc enters any $\phi^{-1}(i)$, so every vertex reaches at most one terminal. 
Since $S_k$ has $k+1$ elements and $D^*$ has $n+1$ vertices and $m+n$ arcs, \cref{thm:one-extreme} solves global $k$-reach-cut in $O(m)+n^{O(k^2)}$ time. Its faster running time in \cref{tab:cut-results} follows by minimizing the total entering weight of $k$ disjoint nonempty vertex sets~\cite{kx,bernath-pap-unions}.

\subsection{Global directed multicut}\label{sec:global-multicut}
Recall that for a fixed loopless demand digraph $J$ on $[k]$, global directed
multicut asks for a minimum-weight arc set $F\subseteq A$ and vertices
$x_1,\ldots,x_k\in V$ (not necessarily distinct) such that $x_i$ cannot reach
$x_j$ in $D-F$ for every demand arc $ij\in A(J)$.
Call a bounded poset $H$ \emph{valid} for $J$ if there
exists a map $\alpha\colon[k]\to H\setminus\{\bot,\top\}$ such that
$\alpha(i)\nleq_H\alpha(j)$ for every demand arc $ij\in A(J)$.
Several indices may map to the same element of $H$.

Inputs with at most one vertex are decided directly, and an edgeless $J$
on a nonempty input admits a constant map with no deletions. Otherwise
$n\ge2$ and $k\ge2$, and we run the algorithm in \cref{fig:multicut-algorithm}.

\begin{figure}[!htbp]
\begin{algo}
\textul{\textsc{Global directed multicut}$(D,w,J)$}:\\
Form $D^+$ by adding vertices $t,s$ and arcs $tv,vs$ ($v\in V$) of sufficiently large weight.\\
For each family $\mathcal R\subseteq 2^{[k]}$ with $|\mathcal R|\le\min\{n,k^2-1\}$:\\
\>Adjoin new extremes $\bot,\top$ to $(\mathcal R,\subseteq)$ to form $H$. Skip this trial unless $H$ is valid for $J$.\\
\>Choose any $\alpha$ witnessing validity and let $M=\alpha([k])$.\\
\>Run the algorithm in \cref{fig:svio-algorithm} on $D^+$ for $H$ with $s,t$ fixed,\\
\>\>using $|M|$ in place of $r$ only in the call to \textsc{CandidateFamily}.\\
If no trial yields a surjection, report infeasibility.\\
Take a cheapest surjection $\phi$ over all trials, with its witness $\alpha$.\\
Return its violated original arcs and a vertex in $V\cap\phi^{-1}(\alpha(i))$ for each $i$.
\end{algo}
\caption{Finding an optimal global directed multicut and its terminals by trying bounded posets.}
\label{fig:multicut-algorithm}
\end{figure}

Every surjection $\phi$ considered maps $t,s$ to $\bot,\top$, respectively,
and hence respects all added arcs. Thus
$\phi^{-1}(\alpha(i))\subseteq V$ is nonempty for every $i\in[k]$.
For every demand $ij\in A(J)$, $\alpha(i)\nleq_H\alpha(j)$, so no path from
the chosen vertex for $i$ to that for $j$ survives deletion of the violated
original arcs.

Conversely, take a feasible cut $F$ with terminal map $i\mapsto x_i$.
If $D-F$ contains $k$ mutually unreachable vertices, the $k$-bicut construction
on these vertices gives a surjection onto $H_k$ of cost at most $w(F)$.
Identifying $i$ with $\{i\}$ realizes $H_k$ in the enumeration.
Because $J$ is loopless, $\alpha(i)=i$ makes $H_k$ valid, and
$|H_k|=k+2\le\min\{n,k^2-1\}+2$ since $n\ge k\ge2$.
Otherwise $D-F$ has no $k$ mutually unreachable vertices. Following Chekuri and Madan~\cite[Section~3.1]{chekuri-madan-demand}, for each $v\in V$,
let $R(v)=\{i\in[k]:x_i\text{ reaches }v\text{ in }D-F\}$.
Let $\mathcal R=\{R(v):v\in V\}$ and adjoin new extremes $\bot,\top$ to $(\mathcal R,\subseteq)$ to form the bounded poset $H$. On every arc $uv$ of $D-F$ we have
$R(u)\subseteq R(v)$, and for every demand $ij\in A(J)$ we have
$i\in R(x_i)\setminus R(x_j)$, so $R(x_i)\nsubseteq R(x_j)$; hence $H$ is
valid with $\alpha(i)=R(x_i)$. Moreover, no $k$ sets in $\{R(v):v\in V\}$ are
pairwise incomparable, as vertices realizing them would be mutually
unreachable in $D-F$. By Dilworth's theorem~\cite{dilworth}, $\{R(v):v\in V\}$
is covered by at most $k-1$ chains; since any chain of subsets of $[k]$ has
size at most $k+1$, we obtain $|H|\le\min\{n,k^2-1\}+2$. Mapping
$t\mapsto\bot$, $s\mapsto\top$, and $v\mapsto R(v)$ gives a surjection onto
$H$ of cost at most $w(F)$.

Among the cheapest surjections with $s,t$ fixed over all
targets in \cref{fig:multicut-algorithm}, choose $\phi$ with the fewest middle vertices.
Let $H$ be its target, $\mathcal R$ its set of middle elements, and $M=\alpha([k])$ for the chosen witness.
Any map into $H$ using $\bot,\top$ and every element of $M$ is surjective onto
its image, which is valid via $\alpha$ and is also tried since its middle
elements form a subfamily of $\mathcal R$. The induced order preserves the cost and
the set of middle vertices. Thus in the proof of \cref{lem:marked-shores} it
suffices to mark the elements of $M$ on both shores, and in the proof of
\cref{lem:poset-positivity} to assign $|M|$ sets bijectively to $M$.
The proof of \cref{lem:poset-family} now applies to $\phi$ with $r=|M|$.
As in the proof of \cref{thm:svio}, some branch retains $\phi$ and fixes
representatives of all middle elements.

We enumerate the families $\mathcal R$ as lexicographically increasing lists of
at most $k^2-1$ incidence vectors of length $k$. This gives $2^{O(k^3)}$ families,
each with at most $(k^2-1)^k$ candidate maps $\alpha$.
Sum parallel weights once in $O(m+n^2)$ time on the common digraph $D^+$.
Since $|M|\le k$, each of the $O(k^2)$ element removals has
$n^{O(k)}$ choices. Each branch tries at most $n^{O(k^2)}$ injections.
The total running time is $O(m)+n^{O(k^3)}$, including recovery
of the terminals and violated original arcs.

For acyclic $J$, it suffices to try $|\mathcal R|\le k$, giving $2^{O(k^2)}$ families and
$O(m)+n^{O(k^2)}$ time. If $D-F$ has fewer than $k$ strongly connected
components, $R(v)$ takes fewer than $k$ values. Otherwise the linear $k$-cut
construction gives a chain of $k$ middle elements, realized by the nonempty
prefixes of $[k]$ and valid by mapping the indices
in reverse topological order of $J$.

\subsection{Preorders with a least or a greatest element}\label{sec:preorders}
A preorder is a set with a reflexive and transitive relation $\le$.
Elements $a,b$ are equivalent if $a\le b$ and $b\le a$; let $\bar H$ be the
quotient poset of equivalence classes, ordered by $[a]\le[b]$ exactly when
$a\le b$. A preorder has a greatest (respectively, least) element precisely
when $\bar H$ does, and is bounded if it has both.

\begin{corollary}\label{cor:preorders}
Let $H$ be a fixed finite preorder on $h$ elements with a greatest element $\top$,
and let $\bar H$ be its quotient poset of equivalence classes.
If for every $x<[\top]$ in $\bar H$ there is exactly one minimal class $a\le x$,
then $\operatorname{SVIO}(H)$ can be solved in $O(m)+n^{O(h^2)}$ time.
Otherwise it is NP-hard even for polynomially bounded positive integer arc weights.
For a preorder with a least element $\bot$, the same conclusions hold with the
condition that for every $x>[\bot]$ in $\bar H$ there is exactly one maximal class
$b\ge x$.
\end{corollary}
\begin{proof}
Reversing the preorder and all input arcs handles a least element, so assume
$H$ has a greatest element $\top$.
If $\bar H$ fails the criterion, $\operatorname{SVIO}(\bar H)$ (for $n\ge|\bar H|$)
reduces to $\operatorname{SVIO}(H)$ by attaching to each vertex $h-1$ copies
joined to it by opposite arcs of weight $w(A)+1$: every optimal surjection
respects the added arcs and maps each vertex and its copies into the same
equivalence class, so NP-hardness follows from \cref{thm:one-extreme}.

Assume now that $\bar H$ satisfies the criterion.
Projection onto $\bar H$ preserves every arc cost. A map to classes lifts to a
surjection onto $H$ precisely when each class $x\in\bar H$ receives at least
$|x|$ vertices: map a distinct vertex of its preimage to each element of $x$,
and map the remaining vertices arbitrarily within $x$.

Fewer than $h$ vertices make the instance infeasible.
Otherwise one class gives cost zero. Consider first the case where $H$ is
bounded, with distinct extreme classes $[\bot]$ and $[\top]$.
Guess a distinct vertex for each original extreme element. Every surjection
supplies such a guess. Contract the representatives of $[\top]$ to
$s$ and those of $[\bot]$ to $t$, and solve the rooted subproblem with
$s$ prescribed to $[\top]$ and $t$ to $[\bot]$. Expanding
$s,t$ supplies the extreme representatives. With two classes one minimum
$s$--$t$ cut suffices per guess.

List the middle classes with one entry per original middle element, and
let $r$ be the length of the list. Require distinct representatives for
its entries and choose an optimum with the fewest middle vertices.
In \cref{lem:marked-shores}, require each marked set to contain distinct
representatives for the list. Retaining either set then preserves feasibility.
In the proofs of \cref{lem:poset-positivity,lem:poset-family}, assign
the entries in order to each group of $r$ disjoint sets and mark one vertex
per set. Each set still maps to one element, so the same boundary estimates apply.
The inner loop of \cref{fig:svio-algorithm} enforces the requirement when it
fixes distinct representatives for the entries before the minimum cut. There
are at most $n^h$ choices for all extreme and middle representatives together.
Since $r$ and the number of classes are at most $h$, the same count gives
$O(m)+n^{O(h^2)}$ time.

For a general preorder $H$ satisfying the criterion with $|\bar H|\ge2$, the
reduction to bounded posets in the proof of \cref{thm:one-extreme} applies
verbatim to the branches $B_i=\{x\in\bar H:a_i\le x<[\top]\}$ with
$p_i=\sum_{x\in B_i}|x|$: guess $|[\top]|$ distinct vertices for $[\top]$
instead of a single vertex $z$, and on each branch $i$ apply the
bounded-preorder algorithm above to the sub-preorder on
$\bigl(\bigcup_{x\in B_i}x\bigr)\cup\{\top'\}$ with a single greatest element
$\top'$. This again takes $O(m)+n^{O(h^2)}$ time.
\end{proof}

Because surjectivity onto a preorder $H$ requires each equivalence class
$x\in\bar H$ to receive at least $|x|$ vertices, $\operatorname{SVIO}(H)$
does not reduce directly to $\operatorname{SVIO}(\bar H)$. For example, in
the unit-weight digraph $u\leftrightarrow v\to w\to z$, the unique zero-cost
surjection onto $T_3$ maps $\{u,v\},\{w\},\{z\}$ in order, whereas replacing
the middle element of $T_3$ by two equivalent elements raises the optimum to
one (attained with $\{v,w\}$ in the middle).

This same cardinality constraint allows \cref{cor:preorders} to capture
size-constrained cut problems: replacing element $i$ of $T_k$ by $d_i$
equivalent elements requires at least $d_i$ vertices in part $i$, which for
fixed positive $d_1,\ldots,d_k$ recovers polynomial-time solvability of
size-constrained undirected $k$-cut~\cite{kx}.

\paragraph{AI disclosure}
We used GPT~6.2~Astra, Gemini~4~Carbon, and Gemini~4~Neon to develop and polish the paper.

\bibliographystyle{abbrvurl}
\bibliography{references}
\end{document}